\documentclass[11pt]{amsart}
\usepackage[T1]{fontenc}
\usepackage{lmodern}
\usepackage{amsmath,amssymb,mathtools}
\usepackage{microtype}
\usepackage{needspace}
\usepackage{xurl}
\usepackage[hidelinks]{hyperref}

\newtheorem{theorem}{Theorem}[section]
\newtheorem{proposition}[theorem]{Proposition}
\newtheorem{corollary}[theorem]{Corollary}
\newtheorem{lemma}[theorem]{Lemma}
\theoremstyle{definition}

\newtheorem{question}{Question}[section]
\theoremstyle{remark}
\newtheorem{remark}[theorem]{Remark}
\newtheorem{example}[theorem]{Example}
\DeclareMathOperator{\Ric}{Ric}

\DeclareMathOperator{\Hess}{Hess}
\DeclareMathOperator{\tr}{tr}
\DeclareMathOperator{\divg}{div}
\numberwithin{equation}{section}

\title[Tensor compactness and Ricci solitons]{A tensor compactness principle and applications to Ricci solitons}
\author{Yalong Shi}
\address{School of Mathematics, Nanjing University, 22 Hankou Road, Nanjing, China}
\email{shiyl@nju.edu.cn}

\author{Yiyan Xu}
\address{School of Mathematics, Nanjing University, 22 Hankou Road, Nanjing, China}
\email{xuyiyan@nju.edu.cn}

\thanks{The first author was supported by NSFC grants No.12371058.}
\thanks{The second author was supported by NSFC grants No.12571218.}
\date{\today}
\subjclass[2020]{Primary 53C20; Secondary 53C25, 53C55, 53E20}
\keywords{Busemann function, divergence-free tensor, gradient shrinking Ricci soliton, curvature}

\begin{document}

\begin{abstract}
We show that a complete connected Riemannian manifold with nonnegative
sectional curvature is compact if it admits a smooth nonnegative
divergence-free symmetric two-tensor whose total trace is finite
and which is positive definite at one point.
A K\"ahler analogue holds for Hermitian tensors under nonnegative
holomorphic bisectional curvature.
As applications, we recover compactness results for gradient shrinking Ricci solitons under
nonnegative sectional or holomorphic bisectional curvature and adapt the
argument to nonnegative second intermediate Ricci curvature.
Using a finite-time weighted identity, we also give an alternative proof
of Xu and Zhang's theorem that a complete K\"ahler-Ricci shrinker with
nonnegative Ricci curvature splits holomorphically and isometrically as
the product of a Gaussian factor and a compact K\"ahler-Ricci shrinker.

\end{abstract}

\maketitle

\section{Introduction}
In studying singularity formation in the Ricci flow, Hamilton
\cite{Hamilton95} introduced the concept of Ricci solitons.
Their importance was further demonstrated in the work of Perelman
\cite{PerelmanEntropy,PerelmanSurgery}.
In particular, gradient shrinking Ricci solitons arise as blow-up
limits at Type I singularities \cite{PerelmanEntropy,Sesum06,Naber,EMT11}.
Recall that a complete Riemannian manifold $(M,g)$ is called a gradient
shrinking Ricci soliton, or a shrinker for short, if it admits a smooth
function $f$ satisfying the normalized soliton equation
\begin{equation}\label{eq:shrinker-intro}
	\Ric+\Hess_g f=\frac{1}{2}g.
\end{equation}
Understanding the geometry and classification of shrinkers is
fundamental to the study of Ricci-flow singularities. One of the   basic
questions is which curvature conditions force
compactness.

In dimension three, Perelman \cite{PerelmanSurgery} proved
compactness for oriented $\kappa$-noncollapsed shrinkers
with positive bounded sectional curvature. Ni and Wallach
\cite{NiWallach} removed the
noncollapsing and curvature boundedness assumptions under nonnegative
Ricci curvature. Cao, Chen, and Zhu \cite{CCZ} then
showed that every complete noncompact nonflat three-dimensional
shrinker is a quotient of the round cylinder $\mathbb S^2\times\mathbb R$.

In full generality for all higher dimensions, Munteanu and Wang \cite{MW} proved that shrinkers with nonnegative sectional curvature and positive Ricci curvature are compact.
Their argument uses a differential
inequality for the smallest eigenvalue of the Ricci tensor and a maximum
principle with a barrier constructed from the potential function $f$ in \eqref{eq:shrinker-intro} to
establish the lower bound $\Ric\geq cf^{-1}g$ for some $c>0$. On a
noncompact shrinker, the scalar curvature would then grow at least
logarithmically in $f$. Volume comparison makes this growth incompatible
with the uniform bound on the average scalar curvature over large
geodesic balls.

The original motivation for this paper was to find an alternative
geometric proof of Munteanu and Wang's compactness theorem. In pursuing
this approach, we obtained a more general compactness theorem for
nonnegative divergence-free symmetric two-tensors on Riemannian manifolds.

\begin{theorem}\label{thm:main}
	Let $(M^n,g)$, $n\geq2$, be a complete connected Riemannian manifold
	with nonnegative sectional curvature. Suppose that $M$ admits a smooth symmetric
	two-tensor $T$ satisfying
	\begin{equation}\label{MainThmCon-1}
		T\geq0,\qquad \divg_gT=0,\qquad
		\int_M\tr_gT\ dV<\infty.
	\end{equation}
	If $T$ is positive definite at one point, then $M$ is compact.
\end{theorem}

The idea of the proof is as follows: assume that $M$ is noncompact and let $b$ be the Busemann function
associated with a minimizing ray.
Under nonnegative sectional curvature, the Busemann functions are convex 
\cite{Wu79}.
Now we integrate $\langle T,\Hess b\rangle$ times
 a suitable increasing function of $b$ multiplied by an additional cutoff function.
Integration by parts using $\divg_gT=0$ gives us an estimate for
$T(\nabla b,\nabla b)$.
Then the finite total trace condition for $T$ forces
$T(\nabla b,\nabla b)=0$ almost everywhere by \eqref{eq:nullity-1}.
Since $T$ is continuous and $|\nabla b|=1$ almost everywhere,
this contradicts the one-point positive definiteness assumption of $T$.

On a K\"ahler manifold with nonnegative holomorphic bisectional
curvature, the Busemann functions are plurisubharmonic
\cite{Wu79}.
For Hermitian tensors we shall use the complex Hessian, whose positivity
follows from this plurisubharmonicity. We have the following compactness
principle, which is the K\"ahler analogue of Theorem \ref{thm:main}.

\begin{theorem}\label{thm:kahler-tensor}
	Let $(M^{2m},g,J)$ be a complete connected K\"ahler manifold with
	nonnegative holomorphic bisectional curvature. Suppose that a smooth $J$-invariant
	symmetric two-tensor $T$ on $M$ satisfies \eqref{MainThmCon-1}.
	If $T$ is positive definite at one point, then $M$ is compact.
\end{theorem}

Theorems~\ref{thm:main} and~\ref{thm:kahler-tensor} apply directly to shrinkers \eqref{eq:shrinker-intro}.
The crucial point is that the weighted tensor $T=e^{-f}\Ric$ is divergence-free and nonnegative if the sectional curvature is nonnegative or,
in the K\"ahler setting, if the holomorphic bisectional curvature
is nonnegative. In both settings the weighted trace is integrable by the
potential estimates of Cao and Zhou \cite{CZ} and volume
comparison. The tensor $T$ thus satisfies \eqref{MainThmCon-1}.

This divergence-free formulation also admits an interpretation
in terms of weighted self-adjoint operators.
In earlier work, Guan, Lu, and the second author
\cite[Section 5, Remark 1]{GLX} observed that the
intrinsic Ricci operator
$\Box_{\mathrm{Ric}}\coloneqq\Ric^{ij}\nabla_i\nabla_j$
is formally self-adjoint with respect to $e^{-f}dV_g$.
For $T=e^{-f}\Ric$, this structure takes the divergence form
\begin{equation}\label{eq:weighted-ricci-operator}
 e^{-f}\Box_{\mathrm{Ric}}u
 =\divg_g\bigl(T(\nabla u)\bigr)
 =\langle T,\Hess_g u\rangle.
\end{equation}
We use the divergence form in \eqref{eq:weighted-ricci-operator} with
an exponential weight for shrinkers with nonnegative second intermediate
Ricci curvature.
For K\"ahler-Ricci shrinkers with $\Ric\geq0$, we first use the divergence
identity at finite time in the proof of Lemma \ref{lem:ricci-limit-orthogonality}.
The orthogonality relation that survives in the limit is used to prove the
holomorphic splitting.

In particular, Theorem \ref{thm:main} recovers Munteanu and Wang's
compactness theorem.

\begin{corollary}[{\cite[Theorem 2 and Corollary 3]{MW}}]\label{cor:ricci}
	Let $(M^n,g,f)$ be a complete connected gradient shrinking Ricci soliton
	with nonnegative sectional curvature. If Ricci curvature is positive definite at one point, then
	$M$ is compact.
\end{corollary}

In the K\"ahler setting,
Theorem \ref{thm:kahler-tensor} recovers Ni's compactness result.

\begin{corollary}[{\cite[Theorem 3(ii)]{NiAncient}}]\label{cor:kahler}
Let $(M^{2m},g,J,f)$ be a complete connected gradient shrinking
K\"ahler-Ricci soliton with nonnegative holomorphic bisectional
curvature. If Ricci curvature is positive definite at one point, then $M$ is compact.
\end{corollary}

These two compactness results raise the question of whether positive
Ricci curvature alone suffices for compactness. This question was
recently emphasized by Chow, Kotschwar, and Munteanu \cite{CKM25}
and by Xu and Zhang \cite{XuZhang26}.

\begin{question}\label{ques:positive-ricci-compactness}
	Must every complete gradient shrinking Ricci soliton satisfying
	$\Ric>0$ be compact?
\end{question}

The compactness result in Corollary~\ref{cor:ricci} extends to shrinkers with positive Ricci curvature and nonnegative second intermediate Ricci curvature by the work of Li and Ni \cite{LiNi} and Wu and Wu \cite{WuWu23}. The latter condition, denoted
by $\operatorname{Ric}_2\geq0$, means that
\begin{equation}\label{eq:ric2-definition}
	K(v,e_1)+K(v,e_2)\geq0,
\end{equation}
for every orthonormal triple $(v,e_1,e_2)$, where $K$ denotes
sectional curvature.

 The condition
$\operatorname{Ric}_2\geq0$ implies $\Ric\geq0$ while allowing
individual sectional curvatures to be negative. Thus $\Ric_2\geq0$ does not supply the full Hessian
comparison.
While the paired second-variation argument parallels that in the
K\"ahler case under nonnegative holomorphic bisectional curvature,
$\Ric_2\geq0$ directly controls Hessian sums in two orthonormal
directions transverse to a minimizing segment.
Using the shrinker structure, we obtain a distributional Busemann
estimate with an error term, as in \eqref{eq:ric2-adapted-hessian}.
Testing this estimate with exponential weights, we can reprove the
following compactness theorem.

\begin{theorem}[{\cite[Theorem 3.1(i) and Remark 3.2]{LiNi};
\cite[Corollary 1.2]{WuWu23}}]\label{thm:ric2}
	Let $(M^n,g,f)$, $n\geq4$, be a complete connected gradient shrinking
	Ricci soliton with $\operatorname{Ric}_2\geq0$ as in
	\eqref{eq:ric2-definition}. If $\Ric$ is positive definite at one point,
	then $M$ is compact.
\end{theorem}

With $\Ric\geq0$ in place of $\Ric>0$ in Question \ref{ques:positive-ricci-compactness}, one expects an isometric
splitting in the noncompact case. See \cite{Cao11ShrinkerSurvey}
and \cite{GLX} for related discussion.

\begin{question}\label{ques:nonnegative-ricci-splitting}
Does the universal cover of every complete noncompact gradient
shrinking Ricci soliton with $\Ric\geq0$ split isometrically as
$\mathbb R^k\times N$ for some $k\geq1$, so that the Euclidean
directions are exactly the null directions of the lifted Ricci tensor?
\end{question}

An affirmative answer would also settle
Question~\ref{ques:positive-ricci-compactness}, since the Ricci
tensor vanishes in the Euclidean directions. Question~\ref{ques:nonnegative-ricci-splitting} was settled under
nonnegative sectional curvature by Guan, Lu, and Xu \cite{GLX}
and Munteanu and Wang \cite{MW}, and, more generally,
under $\operatorname{Ric}_2\geq0$ by Li and Ni \cite{LiNi} and Wu and Wu
\cite{WuWu23}.

In the K\"ahler setting, Li and Ni \cite{LiNi} and Shijin Zhang
\cite{ShijinZhang19} extended Corollary~\ref{cor:kahler} to nonnegative
orthogonal bisectional curvature and answered
Question~\ref{ques:nonnegative-ricci-splitting} under the same assumption.
As shown in \cite{LiNi}, this curvature condition implies $\Ric\geq0$
for complete K\"ahler--Ricci shrinkers.

 Assuming only
$\Ric\geq0$, Xu and Zhang obtained a global holomorphic splitting
for K\"ahler--Ricci shrinkers. We give an alternative proof of
their theorem.

\begin{theorem}[{\cite[Theorem 1.2]{XuZhang26}}]\label{thm:kahler-ricci}
	Let $(M^{2m},g,J,f)$ be a complete connected gradient shrinking
	K\"ahler-Ricci soliton with $\Ric\geq0$. Then $M$ is holomorphically
	isometric to $\mathbb C^k\times N$ for some $0\leq k\leq m$, where
	$\mathbb C^k$ is the Gaussian gradient shrinking Ricci soliton and
	$N$ is a compact gradient shrinking K\"ahler-Ricci soliton with
	nonnegative Ricci curvature.
\end{theorem}

Xu and Zhang \cite{XuZhang26} further
asked whether the compact factor $N$ has strictly positive Ricci
curvature. If one could prove $\Ric_N>0$, then the Euclidean directions
would exhaust the null space of $\Ric$, which in turn would give an affirmative answer
to Question \ref{ques:nonnegative-ricci-splitting} in the K\"ahler setting.

We shall use the limiting-potential construction of Xu and Zhang
\cite{XuZhang26}. In both proofs, the limiting complex Hessian determines
an orthogonal projection, and one can use the Bochner formula to identify the full
Hessian of the limiting potential. Xu and Zhang construct their smooth
projection through a fiber-volume identity, using the Fano
fibration theorem of Sun and Zhang \cite{SunZhang25} and Berndtsson's positivity
theorem for direct images \cite{Berndtsson09}. They deduce the splitting
from the resulting Riemannian submersion structure.

We adapt the weighted divergence argument underlying
Theorems~\ref{thm:main} and~\ref{thm:kahler-tensor} by integrating
against $e^{-f}\Ric$ at finite time. Passing to the limit and pulling
the resulting identity back along the soliton flow, we show that
the complex Hessian of the limiting potential defines a smooth
orthogonal projection with image in the Ricci null space. We then
use the gradient flow of this potential to construct local product
charts and obtain the global splitting in
Lemma~\ref{lem:projection-hessian-splitting}.

Section \ref{sec:kahler-ricci} gives a direct proof of the following
answer to Question \ref{ques:positive-ricci-compactness} in the
K\"ahler setting.

\begin{corollary}[{\cite[Corollary 1.3]{XuZhang26}}]\label{cor:kahler-ricci-compactness}
	Let $(M^{2m},g,J,f)$ be a complete connected gradient shrinking
	K\"ahler-Ricci soliton with $\Ric\geq0$. If $\Ric$ is positive definite
	at one point, then $M$ is compact.
\end{corollary}

The paper is organized as follows.
Section \ref{sec:main-proof} proves Theorems \ref{thm:main}
and \ref{thm:kahler-tensor} by a common integration argument.
Section \ref{sec:geometric-applications} applies the theorems to
shrinkers, proving
Corollaries \ref{cor:ricci} and \ref{cor:kahler}.
The extensions of the method proving
Theorems \ref{thm:ric2} and \ref{thm:kahler-ricci} are presented in
Sections \ref{sec:ric2} and \ref{sec:kahler-ricci}, respectively.
Section~\ref{sec:kahler-ricci} also gives a direct proof of
Corollary~\ref{cor:kahler-ricci-compactness}.

\medskip
\noindent\textbf{AI disclosure} The authors used ChatGPT in exploring proof strategies and drafting some of the proofs. The original motivation for this work was to extend Munteanu and Wang's result to the Ricci positive case. After submitting the authors own draft on some technical partial results, ChatGPT suggested a simpler proof of Munteanu-Wang's theorem. We realized that there is a general ``tensor compactness principle'' underlying this proof, which could apply to other situations as well. The authors are responsible for verifying all AI-assisted content and
for the accuracy and validity of the manuscript.

\section{Tensor compactness principles}\label{sec:main-proof}

\subsection{Busemann functions and Hessian measures}\label{sec:busemann-preliminaries}
Let $(M^n,g)$, $n\geq2$, be a complete connected noncompact
Riemannian manifold. Fix $o\in M$ and let
$\gamma\colon[0,\infty)\to M$ be a unit-speed minimizing ray
starting at $o$.  Let $b_t(x)=t-d(x,\gamma(t))$. 
The Busemann function associated to $\gamma$ is defined by
\begin{equation}\label{eq:busemann}
 b(x)=\lim_{t\to\infty}b_t(x).
\end{equation}
The triangle inequality implies that $b_t$ is nondecreasing in $t$ and that one can bound
$|b_t(x)|$ by $d(o,x)$. The functions $b_t$ and $b$ are both $1$-Lipschitz,
and the convergence is locally uniform. For each $y\in M$, there is a unit-speed
calibrated ray $\sigma$ starting at $y$ \cite[Section 1, Lemma 6]{Wu79}
such that
\begin{equation}\label{eq:busemann-calibration}
 b(\sigma(t))=b(y)+t,\qquad t\geq0.
\end{equation}
At a differentiability point $y$, the derivative in
\eqref{eq:busemann-calibration} at $t=0$ is $db_y(\sigma'(0))=1$.
The $1$-Lipschitz bound forces $|\nabla b(y)|=1$, hence
$|\nabla b|=1$ almost everywhere.
Local uniform convergence and the Lipschitz bound imply weak
$L^2_{\mathrm{loc}}$ convergence of the gradients. Their $L^2$ norms agree
on every relatively compact open set, so
\begin{equation}\label{eq:busemann-gradient-convergence}
 \nabla b_t\longrightarrow\nabla b
 \qquad\text{strongly in }L^2_{\mathrm{loc}}.
\end{equation}

For $w\in L^1_{\mathrm{loc}}(M)$, define its distributional Hessian by
\begin{equation}\label{eq:distributional-hessian-definition}
 \langle\Hess w,\varphi T\rangle
 =\int_M w\,\nabla_j\nabla_i(\varphi T^{ij})\ dV,
\end{equation}
where $T$ is a smooth symmetric covariant two-tensor, $T^{ij}$ is
obtained by raising both indices using $g$, and
$\varphi\in C_c^\infty(M)$. The scalar distribution
$\langle T,\Hess w\rangle$ acts on $\varphi$ by the pairing
$\langle\Hess w,\varphi T\rangle$ in
\eqref{eq:distributional-hessian-definition}.
Following \cite{MMU}, we say that $\Hess w\geq0$ in the sense of
distributions if
\begin{equation}\label{eq:distributional-hessian-nonnegative}
 \langle\Hess w,\varphi V^\flat\otimes V^\flat\rangle\geq0, 
\end{equation}
for all $V\in C^\infty(TM)$, $V^\flat=g(V,\cdot)$, 
$0\leq \varphi\in C_c^\infty(M)$.

For locally Lipschitz $w$, one integration by parts moves the outer
derivative onto $w$. The pairing then involves only its weak gradient, 
\begin{equation}\label{eq:distributional-contraction}
 \begin{aligned}
\bigl\langle\Hess w,\varphi T\bigr\rangle
 &=-\int_M(\nabla_jw)\nabla_i(\varphi T^{ij})\ dV\\
 &=-\int_M T(\nabla\varphi,\nabla w)\ dV
   -\int_M\varphi(\nabla_iT^{ij})(\nabla_jw)\ dV.
 \end{aligned}
\end{equation}

\begin{lemma}\label{lem:busemann-contraction}
Let $b$ be the Busemann function of a unit-speed minimizing ray on
$(M,g)$, as in \eqref{eq:busemann}, and let $T$ be a smooth positive
semidefinite symmetric two-tensor.
Assume either that $M$ has nonnegative sectional curvature, or that
$(M,g,J)$ is K\"ahler with nonnegative holomorphic bisectional curvature
and $T$ is $J$-invariant. Then
\begin{equation}\label{eq:busemann-contraction}
 \langle T,\Hess b\rangle\geq0\qquad\text{as a Radon measure}.
\end{equation}
\end{lemma}
\begin{proof}
Wu \cite[Theorem A(a), (c)]{Wu79} proves that $b$ is geodesically convex
under nonnegative sectional curvature and plurisubharmonic on a K\"ahler
manifold with nonnegative holomorphic bisectional curvature. As explained
in \cite[Section 3(II)]{Wu79}, these properties also hold in the sense of
distributions. Thus, in the respective cases,
\begin{equation}\label{eq:busemann-real-hessian-nonnegative}
 \Hess b\geq0\qquad\text{in the sense of distributions},
\end{equation}
and
\begin{equation}\label{eq:busemann-complex-hessian-nonnegative}
 \sqrt{-1}\partial\bar\partial b\geq0
 \qquad\text{as a }(1,1)\text{-current}.
\end{equation}

Alternatively, \eqref{eq:busemann-real-hessian-nonnegative} and
\eqref{eq:busemann-complex-hessian-nonnegative} follow by passing to the
Busemann limit in Wu's distance comparison estimates
\cite[Section 2, (C5) and (P4)-(P6)]{Wu79}. The nonpositive cut-locus
term of the distance Hessian \cite[Theorem 2.10]{MMU}
contributes nonnegatively to $\Hess b_t$, so the estimates extend
across the cut locus.

Fix a coordinate neighborhood $U$ and a nonnegative test function
$\varphi\in C_c^\infty(U)$. Suppose first that $T$ is positive definite. Then
$T$ admits a decomposition
$T=\sum_{\alpha=1}^{n} V_\alpha^\flat\otimes V_\alpha^\flat$
for smooth vector fields $V_\alpha$ on $U$. Write $V_\alpha^i$ for the
coordinate components of $V_\alpha$. By linearity, the pairing in
\eqref{eq:distributional-hessian-definition} is the sum of the
contributions from the tensors $V_\alpha^\flat\otimes V_\alpha^\flat$,
\begin{equation}\label{eq:real-contraction-test}
 \bigl\langle\langle T,\Hess b\rangle,\varphi\bigr\rangle
 =\sum_{\alpha=1}^{n}\int_U b\,\nabla_j\nabla_i
       (\varphi V_\alpha^i V_\alpha^j)\ dV.
\end{equation}
Under the nonnegative sectional curvature assumption,
\eqref{eq:busemann-real-hessian-nonnegative} allows us to apply
\eqref{eq:distributional-hessian-nonnegative} with $w=b$ and
$V=V_\alpha$. For this test we extend $V_\alpha$ by multiplying it
by a smooth cutoff function supported in $U$ and equal to $1$ near
$\operatorname{supp}\varphi$. Each summand in
\eqref{eq:real-contraction-test} is therefore nonnegative.

On a K\"ahler manifold of complex dimension $m$, the form
$\tau=T(J\cdot,\cdot)$ associated with a positive definite $J$-invariant tensor
$T$ is a positive $(1,1)$-form. Its Hodge dual $*_g\tau$ is strongly
positive of type $(m-1,m-1)$, so $\varphi *_g\tau$ is a strongly
positive test form.
Under the nonnegative holomorphic bisectional curvature assumption,
\eqref{eq:busemann-complex-hessian-nonnegative} gives
\begin{equation}\label{eq:j-contraction}
 \begin{aligned}
 \bigl\langle\langle T,\Hess b\rangle,\varphi\bigr\rangle
 &=2\bigl\langle\sqrt{-1}\partial\bar\partial b,\varphi *_g\tau\bigr\rangle\\
 &=2\int_U b\,\sqrt{-1}\partial\bar\partial(\varphi *_g\tau)\geq0.
 \end{aligned}
\end{equation}

Using a nonnegative partition of unity, we can extend the local inequalities from
\eqref{eq:real-contraction-test} and \eqref{eq:j-contraction} to all of $M$.
For semi-positive $T$, we can first apply the argument to $T+\varepsilon g$ and then let
$\varepsilon\downarrow0$. The distributional limit
$\langle T,\Hess b\rangle$ is still nonnegative. By the Riesz-Markov
representation theorem it is represented by a nonnegative Radon measure,
as asserted in \eqref{eq:busemann-contraction}.
\end{proof}

\subsection{Weighted integration and compactness}

For the Busemann function $b$ and the tensor $T$ in
Lemma \ref{lem:busemann-contraction}, the left-hand side of
\eqref{eq:distributional-contraction} with $w=b$ is an integral against
the measure $\langle T,\Hess b\rangle$. Given a compactly supported
Lipschitz function $\varphi$, we can find smooth functions supported in a
fixed compact set that converge to $\varphi$ uniformly and in $W^{1,1}$.
Passing to the limit, we find that \eqref{eq:distributional-contraction}
also holds for every compactly supported Lipschitz test function $\varphi$.

\begin{proof}[Proof of Theorems \ref{thm:main} and \ref{thm:kahler-tensor}]
Suppose $M$ is noncompact. Fix $o\in M$, write $r=d(o,\cdot)$,
and choose a minimizing ray $\gamma$ from $o$ with Busemann function
$b$. As mentioned in  Subsection \ref{sec:busemann-preliminaries},
$b$ is $1$-Lipschitz and $|\nabla b|=1$ almost everywhere.

Under the hypotheses of either theorem, Lemma \ref{lem:busemann-contraction}
shows that $\langle T,\Hess b\rangle$ is a nonnegative Radon measure.
To test this contraction, take the bounded increasing function
\[
 \Phi(s)=1+\frac{s}{\sqrt{1+s^2}},
\]
which satisfies $0<\Phi<2$ and $\Phi'(s)=(1+s^2)^{-3/2}>0$.
For $L\geq1$, choose compactly supported Lipschitz cutoffs
$0\leq\chi_L\leq1$  with
\begin{equation}\label{eq:radial-cutoffs}
 \chi_L=1\ \text{on }B(o,L),\qquad
 \operatorname{supp}\chi_L\subset B(o,2L),\qquad
 |\nabla\chi_L|\leq2/L.
\end{equation}
Since both the weight $\chi_L\Phi(b)$ and the  measure
$\langle T,\Hess b\rangle$ are nonnegative, we have
\[
 0\leq\int_M\chi_L\Phi(b)\,\langle T,\Hess b\rangle.
\]

As explained at the beginning of this subsection, we can apply \eqref{eq:distributional-contraction} with the Lipschitz test function 
$\varphi=\chi_L\Phi(b)$ and $w=b$.
The term with $\nabla_iT^{ij}$ vanishes by the divergence-free hypothesis
in \eqref{MainThmCon-1},
and the  chain rules give
\begin{equation}\label{eq:Integration-Parts}
 \begin{aligned}
 \int_M\chi_L\Phi(b)\,\langle T,\Hess b\rangle
 &=-\int_M\Phi(b)T(\nabla\chi_L,\nabla b)\ dV\\
 &\quad-\int_M\chi_L\Phi'(b)T(\nabla b,\nabla b)\ dV.
 \end{aligned}
\end{equation}
For $T\geq0$, Cauchy-Schwarz bounds the mixed term $T(v,w)$ in terms
of the diagonal terms, each of which is controlled by the trace,
\begin{equation}\label{eq:tensor-estimates}
 |T(v,w)|^2\leq T(v,v)T(w,w)
 \leq(\tr_gT)^2|v|^2|w|^2.
\end{equation}
Use this inequality in the cutoff term in \eqref{eq:Integration-Parts},
with $v=\nabla\chi_L$ and $w=\nabla b$. The left-hand side of
\eqref{eq:Integration-Parts} is nonnegative. Using $0<\Phi<2$, \eqref{eq:radial-cutoffs}, and $\lvert\nabla b\rvert=1$ almost everywhere, we obtain
\begin{equation}\label{eq:cutoff}
 0\leq\int_M\chi_L\Phi'(b)T(\nabla b,\nabla b)\ dV
 \leq\frac{4}{L}\int_{B(o,2L)}\tr_gT\ dV.
\end{equation}
The right-hand side tends to zero by the finite total trace in
\eqref{MainThmCon-1}. Since the integrands are nonnegative and
$\chi_L\to1$ pointwise, Fatou's lemma gives
\begin{equation}\label{eq:fatou-weighted-vanishing}
 \begin{aligned}
  0&\leq\int_M\Phi'(b)T(\nabla b,\nabla b)\ dV\\
   &\leq\liminf_{L\to\infty}\int_M\chi_L\Phi'(b)T(\nabla b,\nabla b)\ dV=0.
 \end{aligned}
\end{equation}
The weight $\Phi'(b)$ is strictly positive, so the zero integral in
\eqref{eq:fatou-weighted-vanishing} forces
\begin{equation}\label{eq:nullity-1}
 T(\nabla b,\nabla b)=0\qquad\text{a.e. on }M.
\end{equation}
However, positive definiteness of $T$ at $p$ and continuity imply
$T\geq cg$ on a neighborhood $U$ of $p$ for some $c>0$.
Since $|\nabla b|=1$ almost everywhere,
$T(\nabla b,\nabla b)\geq c$ almost everywhere in $U$, contradicting
\eqref{eq:nullity-1}. Hence $M$ is compact.
\end{proof}

\begin{remark}\label{rem:sublinear-growth}
The finite total trace assumption in Theorems \ref{thm:main}
and \ref{thm:kahler-tensor} can be weakened to
\begin{equation}\label{eq:sublinear-tensor-mass}
\liminf_{L\to\infty}\frac{1}{L}\int_{B(o,L)}\tr_g T\,dV=0.
\end{equation}
By \eqref{eq:sublinear-tensor-mass}, choose $R_j\to\infty$ such that
$R_j^{-1}\int_{B(o,R_j)}\tr_gT\ dV\to0$, and set $L_j=R_j/2$.
Along $L_j$ the right-hand side of \eqref{eq:cutoff} tends to zero.
Applying the same Fatou argument, we get the vanishing in \eqref{eq:nullity-1}.
This contradicts the assumption of positive definiteness at one point.
\end{remark}

\begin{remark}\label{rem:finite-pole}
In the Riemannian setting of Theorem \ref{thm:main}, one can work directly with the finite-pole function
\begin{equation}\label{eq:finite-pole-busemann}
	b_L(x)=3L-d(x,\gamma(3L)).
\end{equation}
On $B(o,2L)$ the pole is at least of distance $L$ away, so
$r_{3L}=d(\gamma(3L),\cdot)\geq L$. One can apply the distributional Hessian
comparison \cite[Corollary 2.12]{MMU} to $r_{3L}$,
and use $b_L=3L-r_{3L}$ to reverse the inequality,
\begin{equation}\label{eq:finite-pole-hessian-comparison}
	\Hess b_L\geq-\frac{1}{r_{3L}}
	(g-dr_{3L}\otimes dr_{3L})\,dV_g\geq-\frac{1}{L} g\,dV_g.
\end{equation}
Here $dr_{3L}$ is the weak differential, defined almost everywhere.
The distributional Hessian of the distance is a locally finite tensor-valued
measure away from the pole, which lies outside $\operatorname{supp}\chi_L$.
Thus the smooth approximation argument for Lipschitz tests applies to
$\chi_L\Phi(b_L)$.
The Hessian error contributes at most $2L^{-1}\int_M\chi_L\tr_gT\ dV$.
Together with the cutoff term from \eqref{eq:Integration-Parts} with $b_L$,
this accounts for the coefficient $6/L$ in the estimate
\begin{equation}\label{eq:finite-pole-energy}
	\int_M\chi_L\Phi'(b_L)T(\nabla b_L,\nabla b_L)\,dV
	\leq\frac{6}{L}\int_{B(o,2L)}\tr_gT\,dV.
\end{equation}
Under either the finite total trace assumption or
\eqref{eq:sublinear-tensor-mass}, the right-hand side tends to zero along
a sequence. Fix a relatively compact neighborhood on which $T\geq cg$
for some $c>0$. There $|b_L|\leq r$ keeps $\Phi'(b_L)$ uniformly away
from zero, and $|\nabla b_L|=1$ almost everywhere. For large $L$, the
cutoff is identically one on this neighborhood. The left-hand side
therefore stays bounded away from zero, which proves compactness.
\end{remark}

\section{Applications to shrinkers}\label{sec:geometric-applications}
In this section, we apply the tensor compactness principles to the weighted
Ricci tensor of a shrinker and prove
Corollaries \ref{cor:ricci} and \ref{cor:kahler}.

Let $(M^n,g,f)$ be a complete connected shrinker,
normalized as in \eqref{eq:shrinker-intro}, and let $R$ denote the
scalar curvature of $g$.
After adding a constant to $f$ if necessary, we have
\begin{equation}\label{eq:normalization}
	R+|\nabla f|^2=f.
\end{equation}
We also have
\begin{equation}\label{eq:scalar-gradient}
	\nabla R=2\Ric(\nabla f).
\end{equation}
See \cite{CZ} for these identities.
Define the weighted Ricci tensor by $T=e^{-f}\Ric$.
Combining the contracted second Bianchi identity with
\eqref{eq:scalar-gradient}, we obtain
\begin{equation}\label{eq:weighted-div}
	\nabla^iT_{ij}
	=e^{-f}\bigl(\tfrac{1}{2}\nabla_jR-\Ric_{ij}\nabla^if\bigr)=0,
\end{equation}
so $T$ is divergence-free.

Cao and Zhou \cite[Theorem 1.1]{CZ} showed that the potential grows
quadratically on a noncompact shrinker. For each fixed base point
$o\in M$, their estimate gives
\begin{equation}\label{eq:potential-growth}
	\tfrac{1}{4}(r-c_1)_+^2\leq f\leq\tfrac{1}{4}(r+c_2)^2,
\end{equation}
where $r(x)=d_g(o,x)$, $c_1,c_2\geq0$ depend on the shrinker and on the
base point $o$, and $(s)_+=\max\{s,0\}$. See also the refinement in
\cite[Lemma 2.1]{HM11}.

If $\Ric\geq0$, the Bishop-Gromov volume 
comparison theorem implies that the volume growth is at most Euclidean. Since $f$ grows quadratically by \eqref{eq:potential-growth}
and $R\leq f$ by \eqref{eq:normalization}, we have
\begin{equation}\label{eq:weighted-mass}
	\int_M\tr_gT\ dV=\int_MRe^{-f}\ dV<\infty.
\end{equation}
Since $e^{-f}$ is strictly positive, we also have
\begin{equation}\label{eq:weighted-ricci-positivity}
	\Ric\geq0\ \Longrightarrow\ T\geq0,\qquad
	\Ric_p>0\ \Longrightarrow\ T_p>0\quad(p\in M).
\end{equation}

\begin{proof}[Proof of Corollary \ref{cor:ricci}]
	Let $T=e^{-f}\Ric$. Under nonnegative sectional curvature, $\Ric\geq0$,
	so $T\geq0$ by \eqref{eq:weighted-ricci-positivity}.
	Its divergence vanishes by \eqref{eq:weighted-div}, and its trace is
	integrable by \eqref{eq:weighted-mass}. These are the three conditions
	in \eqref{MainThmCon-1}. At the point $p$ where $\Ric_p>0$, the second
	implication in \eqref{eq:weighted-ricci-positivity} ensures that $T_p$
	is positive definite. Compactness now follows from Theorem \ref{thm:main}.
\end{proof}

\begin{proof}[Proof of Corollary \ref{cor:kahler}]
Nonnegative holomorphic bisectional curvature ensures $\Ric\geq0$.
The verification in Corollary \ref{cor:ricci} shows that $T=e^{-f}\Ric$
satisfies \eqref{MainThmCon-1} and is positive definite at the given point.
Here $\Ric$ is $J$-invariant, so $T(JX,JY)=T(X,Y)$ for all tangent
vectors $X,Y$ at the same point. The Hermitian tensor $T$ therefore
satisfies the hypotheses of Theorem \ref{thm:kahler-tensor}, and
$M$ is compact.
\end{proof}

\section{Shrinkers with nonnegative second intermediate Ricci curvature}\label{sec:ric2}

We begin with the pointwise curvature consequences of nonnegative second intermediate Ricci curvature
 needed for Theorem \ref{thm:ric2}.

At $p\in M$, fix a unit vector $v\in T_pM$ and extend it to an orthonormal basis
$\{e_1=v,e_2,\ldots,e_n\}$ of $T_pM$. Summing \eqref{eq:ric2-definition} over $2\leq i<j\leq n$ counts each $K(v,e_i)$ exactly $n-2$ times, so
\[
 0\leq\sum_{2\leq i<j\leq n}
       \bigl(K(v,e_i)+K(v,e_j)\bigr)
 =(n-2)\Ric(v,v).
\]
The same counting argument applies to the curvature tensor
restricted to any subspace of dimension at least three.
In particular, the restriction to $v^\perp$ has nonnegative scalar
curvature, so
\[
 0\leq R-2\Ric(v,v)
 =2\sum_{2\leq i<j\leq n}K(e_i,e_j).
\]
By homogeneity, the bounds for unit vectors give
\begin{equation}\label{eq:ric2-radial-algebra-1}
	0\leq2\Ric\leq Rg.
\end{equation}

To control negative sectional curvature, suppose that $v,E$ are
orthonormal and $K(v,E)<0$.
In a basis $\{e_1=v,e_2=E,\ldots,e_n\}$, each remaining curvature
$K(v,e_j)$, $3\leq j\leq n$, is at least $-K(v,E)$ by
\eqref{eq:ric2-definition}. Consequently,
\[
	\Ric(v,v)=K(v,E)+\sum_{j=3}^nK(v,e_j)\geq-(n-3)K(v,E).
\]
When $K(v,E)\geq0$, the lower bound below is automatic by
\eqref{eq:ric2-radial-algebra-1}. In either case,
\begin{equation}\label{eq:ric2-radial-algebra-2}
 K(v,E)\geq-\frac{\Ric(v,v)}{n-3}
\end{equation}
for orthonormal $v,E$. 

The radial curvature bound controls
the sectional-curvature term in the index form. The quadratic lower bound
for $f$ along the ray controls the endpoint term after integrating the
soliton equation with a linear weight. The weighted Ricci tensor $T=e^{-f}\Ric$
satisfies $0\leq2T\leq(\tr_gT)g$ by \eqref{eq:ric2-radial-algebra-1} and is
divergence-free by \eqref{eq:weighted-div}. These properties allow us to
contract the corrected Hessian and integrate the resulting inequality.

\begin{proposition}\label{prop:ric2-adapted-hessian}
Let $(M^n,g,f)$, $n\geq4$, be a complete connected noncompact
gradient shrinking Ricci soliton, normalized as in
\eqref{eq:shrinker-intro} and \eqref{eq:normalization}, with
$\Ric_2\geq0$. Let $b$ be the Busemann function associated with a
unit-speed minimizing ray $\gamma$ from $o\in M$, as in
\eqref{eq:busemann}, and take $c_1$ from \eqref{eq:potential-growth}
for the same base point.
Set $T=e^{-f}\Ric$.
Then $\langle T,\Hess b\rangle$ is a locally finite signed Radon
measure and satisfies
\begin{equation}\label{eq:ric2-adapted-hessian}
 \langle T,\Hess b\rangle
 \geq-aT(\nabla b,\nabla b)\,dV_g,
 \qquad a=\frac{\sqrt{f}-(b-c_1)/2}{n-3}.
\end{equation}
\end{proposition}
\begin{proof}
For $t\geq c_1$, use $b_t$ from \eqref{eq:busemann} for the ray $\gamma$.
At a regular point $x$ of $d(\cdot,\gamma(t))$, let
$c\colon[0,\ell]\to M$ be the unit-speed minimizing segment from $x$ to
$\gamma(t)$, with $c'(0)=\nabla b_t(x)$ and $\ell=d(x,\gamma(t))$.
Integrating $(f\circ c)''=1/2-\Ric(c',c')$ with weight $1-s/\ell$
and estimating the endpoint terms, we obtain
\begin{equation}\label{eq:ric2-linear-weight}
 \begin{aligned}
 \int_0^\ell (1-s/\ell)\Ric(c',c')\,ds
 &=df_x(c'(0))+\frac{\ell}{4}+\frac{f(x)-f(\gamma(t))}{\ell}\\
 &\leq\sqrt{f(x)}-\frac{b_t(x)-c_1}{2}+\frac{f(x)}{\ell}.
 \end{aligned}
\end{equation}
For the inequality, we use $|df|\leq\sqrt{f}$ and
$4f(\gamma(t))\geq(t-c_1)^2=(\ell+b_t(x)-c_1)^2$.

For a unit vector $E\perp c'(0)$, use its parallel translate along $c$
multiplied by $1-s/\ell$. The index form of this field bounds
$-\Hess_g b_t(E,E)$ from above by the second variation formula
\cite[Section 2, (C5)]{Wu79},
\begin{equation}\label{eq:ric2-linear-index}
 -\Hess_g b_t(E,E)
 \leq\frac{1}{\ell}-\int_0^\ell (1-s/\ell)^2K(c',E)\,ds.
\end{equation}
Since $0\leq(1-s/\ell)^2\leq1-s/\ell$ and $\Ric\geq0$, the radial curvature
bound \eqref{eq:ric2-radial-algebra-2} and the weighted estimate
\eqref{eq:ric2-linear-weight} can be applied in \eqref{eq:ric2-linear-index} to obtain
\begin{equation}\label{eq:ric2-finite-pole-bounds}
 \Hess_g b_t(E,E)\geq-a_t-\varepsilon_t,
\end{equation}
with
\begin{equation}\label{eq:ric2-finite-pole-coefficients}
 a_t=\frac{\sqrt{f}-(b_t-c_1)/2}{n-3},\qquad
 \varepsilon_t=\frac{1+f/(n-3)}{\ell}.
\end{equation}
The coefficient $a_t$ in \eqref{eq:ric2-finite-pole-coefficients}
is nonnegative by $b_t\leq r$ and \eqref{eq:potential-growth}.
For two orthonormal transverse directions, the sum of the curvature
integrals in \eqref{eq:ric2-linear-index} is nonnegative by $\Ric_2\geq0$.
The sum of the two Hessian values is therefore at least $-2/\ell$.
Also $\Hess_g b_t(c'(0),\cdot)=0$. Consider the symmetric form
\begin{equation}\label{eq:ric2-corrected-hessian}
 H=\Hess_g b_t+a_t\,db_t\otimes db_t+\varepsilon_tg.
\end{equation}
In \eqref{eq:ric2-corrected-hessian}, the radial direction is an
eigendirection of $H$ with eigenvalue
$a_t+\varepsilon_t$. On its orthogonal complement, the sum of two
eigenvalues is at least $-2/\ell+2\varepsilon_t\geq0$.
By \eqref{eq:ric2-finite-pole-bounds}, each transverse eigenvalue
is at least $-a_t$, so its sum with the radial eigenvalue is at
least $\varepsilon_t$. Thus every pair of eigenvalues of $H$,
counted with multiplicity, has nonnegative sum.

If $H\geq0$, then $\langle T,H\rangle\geq0$ since $T\geq0$.
If its least eigenvalue $\lambda_1$ is negative, all other eigenvalues
are at least $-\lambda_1$. In an orthonormal eigenbasis of $H$,
with the first vector corresponding to $\lambda_1$, we obtain
\begin{equation}\label{eq:ric2-eigenvalue-contraction}
 \langle T,H\rangle
 \geq(-\lambda_1)(\tr_gT-2T_{11})\geq0
\end{equation}
by \eqref{eq:ric2-radial-algebra-1}.

To handle the cut locus, we use the distributional Hessian
formula of Mantegazza, Mascellani, and Uraltsev
\cite[Theorems 2.7 and 2.10]{MMU} for $r_t=d(\gamma(t),\cdot)$,
\begin{equation}\label{eq:distance-hessian-formula}
 \begin{aligned}
 \Hess r_t&=(\Hess_g r_t)\,dV_g\\
 &\quad-(\nu^\flat\otimes\nu^\flat)
 |\nabla r_t^+-\nabla r_t^-|_g
 \bigl(\mathcal H^{n-1}\!\restriction\operatorname{Cut}(\gamma(t))\bigr).
 \end{aligned}
\end{equation}
Here $\Hess_g r_t$ is the classical Hessian away from the pole and the
cut locus $\operatorname{Cut}(\gamma(t))$, and $\mathcal H^{n-1}$
denotes the Riemannian Hausdorff measure. The unit conormal $\nu^\flat$
and the two one-sided traces $\nabla r_t^\pm$ are defined
$\mathcal H^{n-1}$-almost everywhere on the cut locus.
On the regular set, the lower bound is obtained by expanding
$\langle T,H\rangle\geq0$, using \eqref{eq:ric2-eigenvalue-contraction}
when $\lambda_1<0$. The singular term of $\Hess r_t$ in
\eqref{eq:distance-hessian-formula} is nonpositive. Since $b_t=t-r_t$
and $T\geq0$, the singular contribution to $\langle T,\Hess b_t\rangle$
is nonnegative. The same lower bound thus holds as a measure away
from the pole,
\begin{equation}\label{eq:ric2-finite-pole-contraction}
 \langle T,\Hess b_t\rangle
 \geq-\bigl[a_tT(\nabla b_t,\nabla b_t)
             +\varepsilon_t\tr_gT\bigr]dV_g.
\end{equation}

As $t\to\infty$, $b_t\to b$ locally uniformly, and
$\ell=t-b_t(x)\to\infty$ uniformly on compact subsets. By
\eqref{eq:ric2-finite-pole-coefficients}, $a_t\to a$ and
$\varepsilon_t\to0$ locally uniformly.
The quadratic terms converge in $L^1_{\mathrm{loc}}$ by
\eqref{eq:busemann-gradient-convergence}, while the contractions on the
left converge in distributions. The lower bound in
\eqref{eq:ric2-finite-pole-contraction} therefore persists in the
Busemann limit as the distributional inequality \eqref{eq:ric2-adapted-hessian}.
By the Riesz-Markov representation theorem, the nonnegative distribution
$\langle T,\Hess b\rangle+aT(\nabla b,\nabla b)\,dV_g$
is a locally finite Radon measure.
Since the second summand has locally integrable density, the
contraction itself is a signed Radon measure, as asserted.
\end{proof}

For fixed $\lambda>0$, we test the Hessian inequality
\eqref{eq:ric2-adapted-hessian} against cutoff approximations to
$e^{\lambda b}$. After integrating by parts and removing the cutoff,
we obtain the global weighted integral estimate \eqref{eq:ric2-global-exponential} below.

\begin{lemma}\label{lem:ric2-exponential-balance}
Let $b,T,a$ be as in Proposition \ref{prop:ric2-adapted-hessian}.
Then, for every $\lambda>0$,
\begin{equation}\label{eq:ric2-global-exponential}
 \int_M(a-\lambda)e^{\lambda b}
       T(\nabla b,\nabla b)\ dV\geq0.
\end{equation}
\end{lemma}
\begin{proof}
Fix $\lambda>0$ and take $\chi_L$ from \eqref{eq:radial-cutoffs}.
Use $\chi_Le^{\lambda b}$ to test \eqref{eq:ric2-adapted-hessian}.
The contraction is a signed Radon measure by
Proposition \ref{prop:ric2-adapted-hessian}, so
\eqref{eq:distributional-contraction} applies to this compactly
supported Lipschitz test. The divergence term vanishes, leaving the
derivatives of the cutoff and the exponential weight,
\begin{equation}\label{eq:ric2-weighted-integration}
 \begin{aligned}
 	\int_M \chi_Le^{\lambda b} aT(\nabla b,\nabla b)\,dV_g &\geq
 -\int_M\chi_Le^{\lambda b}\langle T,\Hess b\rangle\\
 &=\int_Me^{\lambda b}T(\nabla\chi_L,\nabla b)\ dV\\
 &\quad+\lambda\int_M\chi_Le^{\lambda b}T(\nabla b,\nabla b)\ dV.
 \end{aligned}
\end{equation}
Move the term proportional to $\lambda$ in
\eqref{eq:ric2-weighted-integration} to the left,
\begin{equation}\label{eq:ric2-cutoff-identity}
 \int_M\chi_L(a-\lambda)e^{\lambda b}
       T(\nabla b,\nabla b)\ dV
 \geq\int_Me^{\lambda b}T(\nabla\chi_L,\nabla b)\ dV.
\end{equation}

Let $r$ be the distance from the base point of the ray as in
\eqref{eq:potential-growth}. For fixed $\lambda$, the bounds on $f$
imply that $e^{\lambda r-f}$ is bounded above by a Gaussian outside
a compact set. Since $0\leq R\leq f=O(1+r^2)$ and the volume growth
is at most Euclidean by Bishop-Gromov comparison under $\Ric\geq0$,
$(1+r)Re^{\lambda r-f}$ is integrable. Applying \eqref{eq:tensor-estimates} with $b\leq r$, $\lvert\nabla\chi_L\rvert\leq2/L$, and $\lvert\nabla b\rvert=1$ almost everywhere gives
\begin{equation}\label{eq:ric2-cutoff-error}
 \left|\int_Me^{\lambda b}T(\nabla\chi_L,\nabla b)\ dV\right|
 \leq\frac{2}{L}\int_MRe^{\lambda r-f}\ dV\longrightarrow0
 \qquad(L\to\infty).
\end{equation}
Hence the right-hand side of
\eqref{eq:ric2-cutoff-identity} tends to zero.

By \eqref{eq:potential-growth} and $|b|\leq r$, the coefficient
$a$ in \eqref{eq:ric2-adapted-hessian} satisfies
\[
 0\leq a\leq\frac{r+(c_1+c_2)/2}{n-3}.
\]
Thus
\[
 |a-\lambda|\leq a+\lambda\leq C_\lambda(1+r),
 \quad\text{where}\quad
 C_\lambda=\max\left\{\frac{1}{n-3},
 \lambda+\frac{c_1+c_2}{2(n-3)}\right\}.
\]
Using $e^{\lambda b}\leq e^{\lambda r}$ and
$0\leq T(\nabla b,\nabla b)\leq Re^{-f}$ almost everywhere, we obtain
\begin{equation}\label{eq:ric2-integrable-majorant}
 |(a-\lambda)e^{\lambda b}T(\nabla b,\nabla b)|
 \leq C_\lambda(1+r)Re^{\lambda r-f}.
\end{equation}
Since $0\leq\chi_L\leq1$ and $\chi_L\to1$ pointwise, dominated
convergence with the bound in \eqref{eq:ric2-integrable-majorant}
gives \eqref{eq:ric2-global-exponential}.
\end{proof}

\begin{proof}[Proof of Theorem \ref{thm:ric2}]
Suppose that $M$ is noncompact and choose a unit-speed minimizing ray
from $o\in M$. Let $b$ be its Busemann function as in \eqref{eq:busemann},
and take $T$ and $a$ from Proposition \ref{prop:ric2-adapted-hessian}.
For $\lambda>0$, choose $c_\lambda=2(n-3)\lambda$ so that the terms
involving $b$ cancel in the exponent $\lambda b+c_\lambda(a-\lambda)$.
By \eqref{eq:ric2-global-exponential}, inserting the factor
$1+c_\lambda(a-\lambda)$ in the integral of
$e^{\lambda b}T(\nabla b,\nabla b)$ can only increase its value.
The inequality $1+x\leq e^x$ then gives
\begin{equation}\label{eq:ric2-exponential-comparison}
	\int_M e^{\lambda b}T(\nabla b,\nabla b)\ dV
	\leq \int_M e^{\lambda b+c_\lambda(a-\lambda)}
	T(\nabla b,\nabla b)\ dV.
\end{equation}
Substituting $a$ from \eqref{eq:ric2-adapted-hessian} cancels $b$ in the
exponent. Using $2\lambda\sqrt{f}-3f/4\leq4\lambda^2/3$ gives
\begin{equation}\label{eq:ric2-square-completion}
 \lambda b+c_\lambda(a-\lambda)-f
 \leq c_1\lambda-\bigl[2(n-3)-4/3\bigr]\lambda^2-\frac{f}{4}.
\end{equation}
Fix a nonempty compact set $K\subset M$. Since $e^{\lambda b}\geq
e^{\lambda\inf_K b}$ on $K$ and $T\geq0$, we have
\begin{equation}\label{eq:ric2-local-weight-bound}
 0\leq\int_K T(\nabla b,\nabla b)\ dV
 \leq e^{-\lambda\inf_K b}\int_M e^{\lambda b}T(\nabla b,\nabla b)\ dV.
\end{equation}
On the right of \eqref{eq:ric2-exponential-comparison}, the integrand
is bounded by $R e^{\lambda b+c_\lambda(a-\lambda)-f}$, since
$T(\nabla b,\nabla b)\leq\tr_gT=Re^{-f}$ almost everywhere.
Applying \eqref{eq:ric2-square-completion} to the exponent gives
\begin{equation}\label{eq:ric2-global-weight-bound}
 \int_M e^{\lambda b}T(\nabla b,\nabla b)\ dV
 \leq e^{c_1\lambda-[2(n-3)-4/3]\lambda^2}
     \int_M Re^{-f/4}\ dV.
\end{equation}
Insert the global weighted bound \eqref{eq:ric2-global-weight-bound}
into the local estimate \eqref{eq:ric2-local-weight-bound},
\begin{equation}\label{eq:ric2-local-bound-final}
 0\leq\int_K T(\nabla b,\nabla b)\ dV
 \leq e^{(c_1-\inf_K b)\lambda-[2(n-3)-4/3]\lambda^2}
      \int_M Re^{-f/4}\ dV.
\end{equation}
The integral $\int_M Re^{-f/4}\ dV$ is finite by
\eqref{eq:potential-growth}, $0\leq R\leq f$, and Bishop-Gromov volume
comparison. Since $2(n-3)-4/3>0$ for $n\geq4$, letting
$\lambda\to\infty$ in \eqref{eq:ric2-local-bound-final} shows that the
integral over every compact $K$ is zero. Thus
\begin{equation}\label{eq:ric2-directional-nullity}
 T(\nabla b,\nabla b)=0\qquad\text{a.e. on }M.
\end{equation}
Choose a point where $\Ric$ is positive definite. By continuity,
$T\geq cg$ on a neighborhood of that point for some $c>0$. Since
$|\nabla b|=1$ almost everywhere, $T(\nabla b,\nabla b)\geq c$ almost
everywhere on this neighborhood, contradicting
\eqref{eq:ric2-directional-nullity}. Hence $M$ is compact.
\end{proof}

\section{K\"ahler-Ricci shrinkers with nonnegative Ricci curvature}\label{sec:kahler-ricci}

In this section, we prove Theorem \ref{thm:kahler-ricci} and
Corollary \ref{cor:kahler-ricci-compactness}. Let $(M^{2m},g,J,f)$ be a
complete connected K\"ahler-Ricci shrinker with $\Ric\geq0$, normalized
as in \eqref{eq:shrinker-intro} and \eqref{eq:normalization}. Write
$\omega=g(J\,\cdot,\cdot)$ and $\rho=\Ric(J\,\cdot,\cdot)$ for the
K\"ahler form and the Ricci form, respectively. All norms and
contractions are taken with respect to $g$ unless otherwise indicated.

Let $\varphi_s$ be the flow of $\nabla f$, given by
\begin{equation}\label{eq:potential-flow}
 \frac{d}{ds}\varphi_s(x)=\nabla f(\varphi_s(x)),\qquad \varphi_0(x)=x.
\end{equation}
Note that $\nabla f$ is complete \cite{Zhang09}, so the flow exists for all $s\in\mathbb R$.
Since $\nabla f$ is real holomorphic, $\varphi_s$ is a biholomorphism
for each $s\in\mathbb R$. We follow the rescaling of Xu and Zhang
\cite{XuZhang26}, who use the normalization
$\Ric+\Hess f=g$. Passing from $g$ to $g/2$ in
\eqref{eq:shrinker-intro} doubles the gradient vector field, so time
$s/2$ in their normalization corresponds to time $s$ for $\varphi_s$.
With our normalization the rescaled metric and potential are
\begin{equation}\label{eq:rescaled-family}
 g_s=e^{-s}\varphi_s^*g,\qquad
 \omega_s=e^{-s}\varphi_s^*\omega,\qquad
 F_s=e^{-s}f\circ\varphi_s\qquad(s\geq0).
\end{equation}
Differentiating $g_s$ using  \eqref{eq:shrinker-intro}, and passing to the associated K\"ahler forms, we obtain
\begin{equation}\label{eq:rescaled-form-monotonicity}
 \begin{aligned}
 \frac{d}{ds}g_s
 &=e^{-s}\varphi_s^*(2\Hess f-g)=-2e^{-s}\varphi_s^*\Ric\leq0,\\
 \frac{d}{ds}\omega_s&=-2e^{-s}\varphi_s^*\rho\leq0.
 \end{aligned}
\end{equation}
Differentiating $F_s$ and using \eqref{eq:normalization}, we obtain
\begin{equation}\label{eq:rescaled-potential-monotonicity}
 \frac{d}{ds}F_s=e^{-s}(|\nabla f|^2-f)\circ\varphi_s
 =-e^{-s}R\circ\varphi_s\leq0.
\end{equation}

Since $g_s$ and $\omega_s$ are positive and decreasing, they have pointwise limits
\begin{equation}\label{eq:limit-form-def}
  g_\infty=\lim_{s\to\infty}g_s, \quad  \omega_\infty=\lim_{s\to\infty}\omega_s.
\end{equation}
In particular, $g_\infty(X,Y)=\omega_\infty(X,JY)$.
Define the fiberwise endomorphisms $P_s,P\colon TM\to TM$ by
\begin{equation}\label{eq:limit-endomorphism-def}
	P_s=g^{-1}g_s,\qquad P=g^{-1}g_\infty=\lim_{s\to\infty}P_s.
\end{equation}
Both endomorphisms are self-adjoint and commute with $J$.
In summary, we have 
\begin{equation}\label{eq:limit-metric-bounds}
 0\leq\omega_\infty\leq\omega_s\leq\omega,\qquad
 0\leq g_\infty\leq g_s\leq g,\qquad
 0\leq P\leq P_s\leq I.
\end{equation}

By \eqref{eq:rescaled-potential-monotonicity} and $f\geq0$, we have
$0\leq F_s\leq f$. Using $g_s\leq g$ and \eqref{eq:normalization}, we
also have
\begin{equation}\label{eq:rescaled-F-gradient}
 |dF_s|_g^2\leq |dF_s|_{g_s}^2
 =e^{-s}|\nabla f|_g^2\circ\varphi_s\leq F_s\leq f.
\end{equation}
Thus $F_s$ decreases to a locally Lipschitz function
\begin{equation}\label{eq:limit-potential-def}
 F=\lim_{s\to\infty}F_s,\qquad 0\leq F\leq f.
\end{equation}
The convergence is locally uniform by the local Lipschitz bound in
\eqref{eq:rescaled-F-gradient}.

Geometrically, $F$ can be interpreted as one quarter of the square
of the limiting distance $\lim_{s\to\infty}d_{g_s}(p,x)$, where $p$
is a minimum point of $f$. Taking square roots in the growth estimate
\eqref{eq:potential-growth} with base point $p$ bounds the difference
between $d_g(p,\cdot)$ and $2\sqrt f$ uniformly,
\begin{equation}\label{eq:potential-distance-comparison}
 \bigl|d_g(p,y)-2\sqrt{f(y)}\bigr|\leq C\qquad(y\in M).
\end{equation}
The point $p$ is fixed by the flow. Evaluate
\eqref{eq:potential-distance-comparison} at $\varphi_s(x)$ and rescale
the distance by \eqref{eq:rescaled-family},
\[
 \bigl|d_{g_s}(p,x)-2\sqrt{F_s(x)}\bigr|
 =e^{-s/2}\bigl|d_g(p,\varphi_s(x))-2\sqrt{f(\varphi_s(x))}\bigr|
 \leq Ce^{-s/2}.
\]
The rescaled error tends to zero, so
\begin{equation}\label{eq:limit-potential-distance}
 \lim_{s\to\infty}d_{g_s}(p,x)=2\sqrt{F(x)}.
\end{equation}

\begin{example}[A product shrinker]\label{ex:compact-gaussian-product}
Let $(N^{2\ell},g_N,J_N,f_N)$ be a compact connected K\"ahler-Ricci
shrinker with $\Ric_N\geq0$, normalized as in
\eqref{eq:shrinker-intro} and \eqref{eq:normalization}. On
$M=\mathbb C^k\times N$, $k\geq1$, take the product metric
$g=g_{\mathrm E}\oplus g_N$, the product complex structure, and the
potential $f(z,y)=|z|^2/4+f_N(y)$, where $g_{\mathrm E}$ is the
Euclidean metric. Write $\eta_s$ for the flow of $\nabla^{g_N}f_N$.
By \eqref{eq:potential-flow}, the soliton flow acts by dilation on the
Gaussian factor and by $\eta_s$ on $N$. The rescaled quantities in
\eqref{eq:rescaled-family} split accordingly,
\begin{equation}\label{eq:compact-gaussian-flow}
 \begin{aligned}
 \varphi_s(z,y)&=(e^{s/2}z,\eta_s(y)),\\
 g_s&=g_{\mathrm E}\oplus e^{-s}\eta_s^*g_N,\\
 F_s(z,y)&=|z|^2/4+e^{-s}f_N(\eta_s(y)).
 \end{aligned}
\end{equation}
By \eqref{eq:rescaled-form-monotonicity}, the $N$-block
$e^{-s}\eta_s^*g_N$ in \eqref{eq:compact-gaussian-flow} decreases.
Since $\eta_s$ is isotopic to the identity, $\eta_s^*\omega_N$ and
$\omega_N$ represent the same K\"ahler class. The integral of
$\tr_{g_N}(e^{-s}\eta_s^*g_N)$ over $N$ is therefore
$2\ell e^{-s}\operatorname{Vol}_{g_N}(N)$. Its limit is zero, so
$e^{-s}\eta_s^*g_N$ tends to zero almost everywhere. Since $f_N$ is
bounded, $F_s$ converges uniformly to $F$. In particular,
\begin{equation}\label{eq:compact-gaussian-limit}
 F(z,y)=|z|^2/4 \quad\text{on }M,\qquad
 g_\infty=g_{\mathrm E}\oplus 0 \quad\text{a.e. on }M.
\end{equation}
The flow of $\nabla F$ sends $(z,y)$ to $(e^{t/2}z,y)$ at time $t$.
As $t\to-\infty$, it sends each point to its limit $(0,y)$ in
$F^{-1}(0)$.  
\end{example}

The following identities will be used in the weighted integration
argument. For the corresponding first-order identities, see
\cite[proof of Lemma 3.8]{XuZhang26}.

\begin{lemma}\label{lem:limiting-potential}
Let $F$, $\omega_\infty$, and $P$ be defined by
\eqref{eq:limit-potential-def}, \eqref{eq:limit-form-def}, and
\eqref{eq:limit-endomorphism-def}, respectively. Then
\begin{equation}\label{eq:rescaled-limit-form}
 0\leq\omega_\infty=2\sqrt{-1}\,\partial\bar\partial F\leq\omega
 \qquad\text{as currents}.
\end{equation}
In particular, $F\in W^{2,p}_{\mathrm{loc}}\cap C^{1,\alpha}_{\mathrm{loc}}$
for $1<p<\infty$ and $0<\alpha<1$. Moreover,
\begin{align}
 \nabla F&=P\nabla f\qquad\text{a.e. on }M,\label{eq:rescaled-gradient-duality}\\
 g(\nabla F,\nabla f)&=F\qquad\text{on }M.\label{eq:rescaled-limit-potential-value}
\end{align}
We also have
\begin{equation}\label{eq:limit-potential-gradient}
 |\nabla F|\leq\sqrt{f}\qquad\text{on }M.
\end{equation}
\end{lemma}
\begin{proof}
For the reader's convenience, we give Xu and Zhang's argument
\cite[equations (3.10)-(3.11)]{XuZhang26} for the complex Hessian identity
\eqref{eq:rescaled-limit-form} in our normalization.
After pulling back the complex soliton equation
$\rho+\sqrt{-1}\partial\bar\partial f=\omega/2$ by $\varphi_s$ and
multiplying by $2e^{-s}$, we obtain from \eqref{eq:rescaled-form-monotonicity}
\begin{equation}\label{eq:rescaled-complex-evolution}
 2\sqrt{-1}\partial\bar\partial F_s=\omega_s+\partial_s\omega_s.
\end{equation}
Define $V_s=\int_0^s e^t F_t\,dt$. After multiplication by $e^t$,
the right-hand side of \eqref{eq:rescaled-complex-evolution} at
time $t$ is $\partial_t(e^t\omega_t)$. Integrating from $0$ to $s$ and using $e^s\omega_s=\varphi_s^*\omega$, we obtain
\begin{equation}\label{eq:finite-time-form-potential}
 \varphi_s^*\omega-\omega=2\sqrt{-1}\partial\bar\partial V_s.
\end{equation}
Consequently,
\[
 2\sqrt{-1}\partial\bar\partial(e^{-s}V_s)=\omega_s-e^{-s}\omega,
 \qquad e^{-s}V_s=\int_0^s e^{-u}F_{s-u}\,du.
\]
The integral converges locally uniformly to $F$ by dominated
convergence, using $F_t\to F$ locally uniformly and $0\leq F_t\leq f$
for $t\geq0$. On the right of the form identity, the limit as a
current is $\omega_\infty$ by \eqref{eq:limit-metric-bounds}.
Thus the limit of the identity is \eqref{eq:rescaled-limit-form}.

The distributional Laplacian of $F$ is the trace of $\omega_\infty$
by \eqref{eq:rescaled-limit-form}. It satisfies
$0\leq\Delta F=\tr_\omega\omega_\infty\leq m$, so interior elliptic
regularity and Sobolev embedding apply.

For fixed $t\in\mathbb R$ and $s+t\geq0$, the flow law implies 
$F_s\circ\varphi_t=e^tF_{s+t}$ and $\varphi_t^*g_s=e^tg_{s+t}$.
Letting $s\to\infty$, we obtain
\begin{equation}\label{eq:limit-flow-equivariance}
 F\circ\varphi_t=e^tF,\qquad \varphi_t^*g_\infty=e^tg_\infty.
\end{equation}
Since $F$ is $C^1$, differentiating the first identity at $t=0$
gives \eqref{eq:rescaled-limit-potential-value}.
The soliton flow preserves its generating vector field $\nabla f$.
Thus
\begin{equation}\label{eq:rescaled-potential-differential}
 dF_s=g_s(\nabla f,\cdot),\qquad \nabla F_s=P_s\nabla f.
\end{equation}
By \eqref{eq:limit-metric-bounds}, $P_s\nabla f\to P\nabla f$ in
$L^p_{\mathrm{loc}}$ for each finite $p\geq1$. Since $F_s\to F$ locally
uniformly, the limit of these gradients is exactly \eqref{eq:rescaled-gradient-duality}. Finally, 
\eqref{eq:limit-potential-gradient} follows almost everywhere from
$0\leq P\leq I$ and $|\nabla f|^2\leq f$, and then everywhere
by continuity of $\nabla F$.
\end{proof}

We next establish a Ricci orthogonality relation by finite-time
integration against the divergence-free tensor $e^{-f}\Ric$.

\begin{lemma}\label{lem:ricci-limit-orthogonality}
Let $g_s$ and $P$ be as in \eqref{eq:rescaled-family} and
\eqref{eq:limit-endomorphism-def}.
For each $s\geq0$,
\begin{equation}\label{eq:finite-time-weighted-identity}
 \int_Me^{-f}\langle\Ric,g_s\rangle_g\ dV
 =e^{-s}\int_MRe^{-f}\ dV.
\end{equation}
Consequently,
\begin{equation}\label{eq:limit-ricci-orthogonality}
 (g^{-1}\Ric)\circ P=0\qquad\text{a.e. on }M.
\end{equation}
\end{lemma}
\begin{proof}
Let $V_s$ be the time integral defined in the proof of
Lemma \ref{lem:limiting-potential}. Because $\Ric$ is $J$-invariant,
its contraction with $\Hess V_s$
depends only on the $J$-invariant part of the Hessian. Contract
\eqref{eq:finite-time-form-potential} with $\rho$, using the
correspondence between tensors and forms in \eqref{eq:j-contraction},
\begin{equation}\label{eq:finite-time-contraction-identity}
 \begin{aligned}
 \langle\Ric,\varphi_s^*g-g\rangle_g
 &=2\langle\rho,\varphi_s^*\omega-\omega\rangle_g\\
 &=4\langle\rho,\sqrt{-1}\partial\bar\partial V_s\rangle_g
 =2\langle\Ric,\Hess V_s\rangle_g.
 \end{aligned}
\end{equation}

Fix $s$ and choose a smooth cutoff $\eta_L=\chi(f/L^2)$, where
$0\leq\chi\leq1$, $\chi=1$ on $[0,1]$, $\chi=0$ on $[2,\infty)$,
and $|\chi'|\leq2$. The cutoff has compact support by
\eqref{eq:potential-growth}. Since $e^{-f}\Ric$ is divergence-free
by \eqref{eq:weighted-div}, integration by parts moves one derivative
from $V_s$ onto $\eta_L$,
\begin{equation}\label{eq:finite-time-integration}
 \int_M\eta_Le^{-f}\langle\Ric,\Hess V_s\rangle_g\ dV
 =-\int_Me^{-f}\Ric(\nabla\eta_L,\nabla V_s)\ dV.
\end{equation}
Note that
$|\nabla V_s|\leq(e^s-1)\sqrt{f}$ by \eqref{eq:rescaled-F-gradient}. Also
$|\nabla\eta_L|\leq2\sqrt{f}/L^2$, with the gradient supported
where $L^2\leq f\leq2L^2$. It follows from
\eqref{eq:tensor-estimates} that
\[
 \left|\int_Me^{-f}\Ric(\nabla\eta_L,\nabla V_s)\ dV\right|
 \leq4(e^s-1)\int_{\{f\geq L^2\}}Re^{-f}\ dV.
\]
The right-hand side tends to zero as $L\to\infty$ by
\eqref{eq:weighted-mass}.
On the left of \eqref{eq:finite-time-integration}, we use
\eqref{eq:finite-time-contraction-identity} and
$0\leq\varphi_s^*g\leq e^sg$ to bound the contracted metric difference
in absolute value by $(1+e^s)R$. By dominated convergence,
\[
 \int_Me^{-f}\langle\Ric,\varphi_s^*g-g\rangle_g\ dV=0,
\]
which is equivalent to \eqref{eq:finite-time-weighted-identity}.

The estimate $0\leq\langle\Ric,g_s\rangle_g\leq R$ from
\eqref{eq:limit-metric-bounds} allows us to pass to the limit in the
weighted identity \eqref{eq:finite-time-weighted-identity}.
The limiting contraction
$\langle\Ric,g_\infty\rangle_g=\tr((g^{-1}\Ric)\circ P)$ is
nonnegative and has zero weighted integral, so it vanishes almost
everywhere. Since $g^{-1}\Ric$ and $P$ are nonnegative self-adjoint
endomorphisms, \eqref{eq:limit-ricci-orthogonality} follows.
\end{proof}

To control $F$ on a noncompact shrinker, we first estimate the derivative
of $f$ along calibrated rays. The next two lemmas also apply to
Riemannian shrinkers.

\begin{lemma}\label{lem:ray-potential-derivative}
Let $(M^n,g,f)$ be a complete connected noncompact gradient
shrinking Ricci soliton with $\Ric\geq0$, normalized as in
\eqref{eq:shrinker-intro} and \eqref{eq:normalization}.
Let $b$ be the Busemann function in \eqref{eq:busemann} for a
unit-speed minimizing ray from $o\in M$, and let $c_1$ be the
constant in \eqref{eq:potential-growth} for the same base point.
Suppose that $\sigma$ is a unit-speed calibrated ray from $x\in M$
as in \eqref{eq:busemann-calibration}. Then
\begin{equation}\label{eq:ray-potential-derivative}
 df_x(\sigma'(0))\geq\tfrac{1}{2}(b(x)-c_1).
\end{equation}
In particular, $df(\nabla b)\geq(b-c_1)/2$ almost everywhere.
\end{lemma}
\begin{proof}
By \eqref{eq:shrinker-intro} and $\Ric\geq0$, we have
$\Hess_g f=\tfrac{1}{2}g-\Ric\leq\tfrac{1}{2}g$.
In particular, $(f\circ\sigma)''=\Hess_g f(\sigma',\sigma')\leq\tfrac{1}{2}$
along the unit-speed geodesic $\sigma$.
The function $s\mapsto f(\sigma(s))-s^2/4$ is concave, so it lies
below its tangent line at $s=0$. In particular,
\begin{equation}\label{eq:ray-potential-upper-bound}
 f(\sigma(s))\leq f(x)+s\,df_x(\sigma'(0))+\frac{s^2}{4}.
\end{equation}
Along the same ray, $r\geq b$ and $b(\sigma(s))=b(x)+s$ by
\eqref{eq:busemann-calibration}. The lower bound in
\eqref{eq:potential-growth} therefore applies with $b(x)+s$ in
place of $r$ for sufficiently large $s$. Together with
\eqref{eq:ray-potential-upper-bound}, this bounds $f(\sigma(s))$
on both sides,
\begin{equation}\label{eq:ray-potential-two-sided-bound}
 \frac{(b(x)+s-c_1)^2}{4}
 \leq f(\sigma(s))
 \leq f(x)+s\,df_x(\sigma'(0))+\frac{s^2}{4}.
\end{equation}
Canceling $s^2/4$ in \eqref{eq:ray-potential-two-sided-bound},
dividing by $s$, and letting $s\to\infty$ proves
\eqref{eq:ray-potential-derivative}.
At a differentiability point $x$ of $b$, take a calibrated ray
$\sigma$ from $x$ as in Subsection \ref{sec:busemann-preliminaries}.
Differentiating \eqref{eq:busemann-calibration} at $t=0$ gives
$g(\nabla b(x),\sigma'(0))=1$. Since $|\nabla b(x)|\leq1$ and
$|\sigma'(0)|=1$, we have $\sigma'(0)=\nabla b(x)$.
The almost-everywhere estimate now follows from
\eqref{eq:ray-potential-derivative}.
\end{proof}

\begin{lemma}\label{lem:escaping-trajectory}
Let $(M^n,g,f)$ be a complete connected gradient shrinking Ricci soliton
with $\Ric\geq0$, normalized by \eqref{eq:shrinker-intro} and
\eqref{eq:normalization}. Let $F$ be the limit potential in
\eqref{eq:limit-potential-def}. If $M$ is noncompact, let $\gamma$ be a
unit-speed minimizing ray from $o$ with Busemann function $b$, and
take $c_1$ from \eqref{eq:potential-growth} with base point $o$.
Then
\begin{equation}\label{eq:limit-potential-busemann-bound}
 F(x)\geq\tfrac14(b(x)-c_1)_+^2\qquad(x\in M),
\end{equation}
and
\begin{equation}\label{eq:limit-potential-ray-asymptotic}
 \lim_{t\to\infty}\frac{F(\gamma(t))}{t^2}=\tfrac14.
\end{equation}
In particular, $M$ is compact if and only if $F\equiv0$.
\end{lemma}
\begin{proof}
The limit $F$ exists and satisfies $0\leq F\leq f$ by
\eqref{eq:rescaled-potential-monotonicity}, which also holds for
Riemannian shrinkers. If $M$ is compact, boundedness of $f$ gives
$F\equiv0$.

Suppose that $M$ is noncompact. The estimate
$df(\nabla b)\geq(b-c_1)/2$ in Lemma \ref{lem:ray-potential-derivative}
holds almost everywhere on $M$. Its exceptional set may contain
a segment of a soliton trajectory, so we use a smooth lower support
for $b$ at each point.

Fix $y\in M$ and choose a unit-speed calibrated ray $\sigma$ from $y$
as in \eqref{eq:busemann-calibration}. Take $\varepsilon>0$ small
enough that $\sigma(\varepsilon)$ lies in a strongly convex normal
neighborhood of $y$. The function
\begin{equation}\label{eq:busemann-lower-support}
 z\longmapsto b(\sigma(\varepsilon))-d_g(z,\sigma(\varepsilon))
\end{equation}
is a smooth lower support for the Busemann function $b$ at $y$, with
gradient $\sigma'(0)$ there.

For fixed $x\in M$, the function $s\mapsto b(\varphi_s(x))$ is
locally Lipschitz. At a time $s$ when $b(\varphi_s(x))$ is differentiable,
its difference from the lower support \eqref{eq:busemann-lower-support}
at $y=\varphi_s(x)$ has a local minimum along the flow.
The derivatives therefore agree, and \eqref{eq:ray-potential-derivative}
gives
\[
	\frac{d}{ds}b(\varphi_s(x))=df_y(\sigma'(0))
	\geq\tfrac12\bigl(b(\varphi_s(x))-c_1\bigr)
	\qquad\text{for a.e. }s.
\]
Multiplying by $e^{-s/2}$ and integrating gives
\begin{equation}\label{eq:busemann-flow-growth}
 b(\varphi_s(x))-c_1\geq e^{s/2}(b(x)-c_1)\qquad(s\geq0).
\end{equation}
Moreover, since  $b\leq d_g(o,\cdot)$, we have 
$4f\geq(b-c_1)_+^2$ from \eqref{eq:potential-growth}. Applying this bound at
$\varphi_s(x)$ and taking positive parts in \eqref{eq:busemann-flow-growth},
we obtain
\[
 4F_s(x)\geq e^{-s}\bigl(b(\varphi_s(x))-c_1\bigr)_+^2
 \geq \bigl(b(x)-c_1\bigr)_+^2.
\]
Letting $s\to\infty$, we get \eqref{eq:limit-potential-busemann-bound}.

Along $\gamma$, we have $b(\gamma(t))=t$. Combining
\eqref{eq:limit-potential-busemann-bound} with $F\leq f$ and the
upper bound in \eqref{eq:potential-growth}, we find
\[
 \tfrac14(t-c_1)_+^2\leq F(\gamma(t))
 \leq f(\gamma(t))\leq\tfrac14(t+c_2)^2.
\]
Dividing by $t^2$ and letting $t\to\infty$, we have  
\eqref{eq:limit-potential-ray-asymptotic}. In particular,
$F\not\equiv0$ when $M$ is noncompact.
\end{proof}

\begin{proof}[Proof of Corollary \ref{cor:kahler-ricci-compactness}]
The soliton metric is real analytic \cite[Theorem 1]{Ivey96}, so
$\det(g^{-1}\Ric)$ is real analytic. On the connected manifold $M$,
the determinant is positive at one point and thus vanishes only on
a set of measure zero. Since $\Ric\geq0$, it is positive definite
almost everywhere. Wherever $\Ric$ is invertible and
\eqref{eq:limit-ricci-orthogonality} holds, $P=0$.
By \eqref{eq:rescaled-gradient-duality} and
\eqref{eq:rescaled-limit-potential-value}, $F$ vanishes almost
everywhere and hence everywhere by continuity.
Lemma \ref{lem:escaping-trajectory} then implies compactness.
\end{proof}

To prove the splitting, we pull back \eqref{eq:limit-ricci-orthogonality}
along the soliton flow. The resulting identity first shows that
$P$ is a projection almost everywhere. Its smoothness then follows
from the equation for $\Delta F$.

\begin{lemma}\label{lem:limit-projection}
The endomorphism $P$ in \eqref{eq:limit-endomorphism-def} has a smooth
representative $\widehat P$ that is a $J$-linear orthogonal projection
of constant real rank $2k$, with $0\leq k\leq m$. The smooth tensor
$\widehat g_\infty=g(\widehat P\,\cdot,\cdot)$ agrees almost everywhere
with the pointwise limit $g_\infty$. The function $F$ is smooth and
satisfies
\begin{equation}\label{eq:limit-full-hessian}
 |\nabla F|^2=F,\qquad \Hess F=\tfrac12\widehat g_\infty.
\end{equation}
\end{lemma}
\begin{proof}
By \eqref{eq:limit-flow-equivariance} and \eqref{eq:rescaled-family},
we have $\varphi_s^*P=g_s^{-1}g_\infty=P_s^{-1}P$. Moreover,
\begin{equation}\label{eq:ricci-endomorphism-pullback}
 \varphi_s^*(g^{-1}\Ric)
 =(\varphi_s^*g)^{-1}\varphi_s^*\Ric
 =e^{-s}g_s^{-1}\varphi_s^*\Ric.
\end{equation}
Combining \eqref{eq:rescaled-form-monotonicity} with
\eqref{eq:ricci-endomorphism-pullback}, we obtain
\begin{equation}\label{eq:rescaled-projection-evolution}
 \frac{dP_s}{ds}
 =g^{-1}\frac{dg_s}{ds}
 =-2e^{-s}g^{-1}\varphi_s^*\Ric
 =-2P_s\,\varphi_s^*(g^{-1}\Ric).
\end{equation}
With \eqref{eq:rescaled-projection-evolution}, pulling back \eqref{eq:limit-ricci-orthogonality} by $\varphi_s$,
we obtain for each fixed $s\geq0$
\begin{equation}\label{eq:limit-projection-transport}
 \begin{aligned}
 \frac{d}{ds}(P_s^{-1}P)
 &=-P_s^{-1}\frac{dP_s}{ds}P_s^{-1}P\\
 &=2\,\varphi_s^*(g^{-1}\Ric)\,\varphi_s^*P\\
 &=2\,\varphi_s^*\bigl((g^{-1}\Ric)\circ P\bigr)=0
 \qquad\text{almost everywhere}.
 \end{aligned}
\end{equation}
On the intersection of the full-measure sets in
\eqref{eq:limit-projection-transport} for rational $s\geq0$,
the derivative vanishes for every $s\geq0$ by continuity in $s$.
Since $P_0=I$, we have $P_s^{-1}P=P$ for all $s\geq0$ on this
full-measure set. Multiplying by $P_s$
and passing to the limit, we obtain
\begin{equation}\label{eq:limit-projection-identities}
 P_sP=P\quad(s\geq0),\qquad P^2=P\qquad\text{a.e. on }M.
\end{equation}

We next determine the rank by comparing $P$ with $I-P_1$. By
\cite{Ivey96}, the metric and the soliton vector field
are real analytic. Thus the flow is real analytic, and so is
$I-P_1$. We claim that
\begin{equation}\label{eq:limit-analytic-kernel}
 \operatorname{Im}P=\ker(I-P_1)\qquad\text{a.e. on }M.
\end{equation}
One inclusion follows from $P_1P=P$. For the other, let
$v\in\ker(I-P_1)$ at a point where \eqref{eq:limit-projection-identities}
holds. By monotonicity, the analytic function $s\mapsto g_s(v,v)$
is constant on $[0,1]$. It is therefore constant for all $s\geq0$.
At the limit, $g(Pv,v)=g(v,v)$, which for an orthogonal projection
means $Pv=v$. This proves \eqref{eq:limit-analytic-kernel}.

By real analyticity and connectedness, $I-P_1$ attains its maximal
rank almost everywhere. Hence \eqref{eq:limit-analytic-kernel}
implies that $\operatorname{rank}_{\mathbb R}P$ is constant almost
everywhere. This rank is even, say $2k$, since $P$ commutes with $J$.
Taking the trace in
\eqref{eq:rescaled-limit-form} now gives
\begin{equation}\label{eq:limit-constant-laplacian}
 \Delta F=\tfrac12\tr_{\mathbb R}P=k
 \qquad\text{in distributions}.
\end{equation}
By elliptic regularity, $F$ is smooth. Its complex Hessian in
\eqref{eq:rescaled-limit-form} determines a smooth tensor
$\widehat g_\infty$ that agrees with $g_\infty$ almost everywhere.
Set $\widehat P=g^{-1}\widehat g_\infty$. The projection, rank, and
orthogonality identities hold for $\widehat P$ everywhere by continuity.

By \eqref{eq:rescaled-gradient-duality} and continuity,
$\nabla F=\widehat P\nabla f$ everywhere. Since $\widehat P$ is an
orthogonal projection, \eqref{eq:rescaled-limit-potential-value} implies
\[
 |\nabla F|^2=g(\widehat P\nabla f,\widehat P\nabla f)
 =g(\widehat P\nabla f,\nabla f)=F.
\]
The $J$-invariant part of $\Hess F$ is $\widehat g_\infty/2$ by
\eqref{eq:rescaled-limit-form}, and its squared norm is $k/2$
since $\widehat P$ has real rank $2k$. In Bochner's formula the Ricci term
vanishes by \eqref{eq:limit-ricci-orthogonality}, and the gradient
of $\Delta F$ vanishes by \eqref{eq:limit-constant-laplacian}.
We thus recover the identity used in \cite[Lemma 3.8]{XuZhang26}
\[
 \begin{aligned}
 \frac{k}{2}
 &=\frac12\Delta|\nabla F|^2
 =|\Hess F|^2+\Ric(\nabla F,\nabla F)\\
 &=\frac{k}{2}+\bigl|\Hess F-\tfrac12\widehat g_\infty\bigr|^2.
 \end{aligned}
\]
Hence $\Hess F=\widehat g_\infty/2$, completing the proof of
\eqref{eq:limit-full-hessian}.
\end{proof}

From now on, $P$ and $g_\infty$ denote the smooth representatives
$\widehat P$ and $\widehat g_\infty$.
Using the Hessian identity in \eqref{eq:limit-full-hessian}, we first
establish a product near $F^{-1}(0)$, then extend it along the flow of
$\nabla F$.

\begin{lemma}[Geometric splitting]\label{lem:projection-hessian-splitting}
Let $(M,g,J)$ be a complete connected K\"ahler manifold. Suppose that
$F\geq0$ is smooth and that $P$ is a smooth $g$-self-adjoint
endomorphism commuting with $J$, with
\begin{equation}\label{eq:projection-hessian-hypotheses}
 |\nabla F|^2=F,\qquad \Hess F=\tfrac12g(P\,\cdot,\cdot),\qquad P^2=P.
\end{equation}
Then $P$ is parallel, and the universal cover of $M$ splits
holomorphically and isometrically as $\mathbb C^k\times N$, where
$2k=\operatorname{rank}P$ and $N$ is a complete K\"ahler manifold.
The lift of $\operatorname{Im}P$ is tangent to the Euclidean factor,
and in Euclidean coordinates centered at a zero the lift of $F$
is $|z|^2/4$.
\end{lemma}
\begin{proof}
Since the rank of a smooth projection is locally constant, the
orthogonal complements $\mathcal H=\operatorname{Im}P$ and
$\mathcal V=\ker P$ are smooth distributions. Write
$g_{\mathcal H}=g(P\,\cdot,\cdot)$ and $g_{\mathcal V}=g-g_{\mathcal H}$.
Since $\Hess F$ is $J$-invariant, the form
$g_{\mathcal H}(J\,\cdot,\cdot)=2\sqrt{-1}\partial\bar\partial F$
is closed, as is $\beta=\omega-2\sqrt{-1}\partial\bar\partial F$.
The kernels of these forms are $\mathcal V$ and $\mathcal H$,
respectively. A closed two-form of constant rank has an integrable
kernel, so both distributions are integrable.

Differentiating $|\nabla F|^2=F$ and using the Hessian identity
give $P\nabla F=\nabla F$. Moreover,
$\nabla_X\nabla F=PX/2$, so $\nabla F$ is real holomorphic since
$PJ=JP$. As $\nabla F\in\ker\beta$ and $d\beta=0$, Cartan's formula
gives $\mathcal L_{\nabla F}\beta=0$. The flow $\psi_t$ of $\nabla F$
preserves $J$ and $\beta$, hence also
$g_{\mathcal V}=\beta(\cdot,J\cdot)$. Since
$\mathcal L_{\nabla F}g=2\Hess F=g_{\mathcal H}$, we have
$\mathcal L_{\nabla F}g_{\mathcal H}=g_{\mathcal H}$. Integrating
these identities and the first identity in \eqref{eq:projection-hessian-hypotheses}, we obtain
\begin{equation}\label{eq:projection-gradient-flow}
 \psi_t^*g_{\mathcal H}=e^tg_{\mathcal H},\qquad
 \psi_t^*g_{\mathcal V}=g_{\mathcal V},\qquad F\circ\psi_t=e^tF.
\end{equation}
In particular, the flow preserves both distributions. Its speed at
$\psi_t(x)$ is $e^{t/2}\sqrt{F(x)}$. Each trajectory has finite length
on every bounded time interval, so completeness gives existence for
all $t$. Integrating the speed from $-\infty$ to $t$ shows that
$\psi_t(x)$ converges as $t\to-\infty$ to a point $p$ with
\begin{equation}\label{eq:projection-backward-limit}
 F(p)=0,\qquad d_g(\psi_t(x),p)\leq2e^{t/2}\sqrt{F(x)}.
\end{equation}

Choose local real product coordinates $(x,y)$ for the two foliations
near $p=(0,0)$, with $x=(x^1,\ldots,x^{2k})$ along $\mathcal H$
and $y$ along $\mathcal V$. Since $\nabla F$ lies in $\mathcal H$, the
function $F$ depends only on $x$ and the flow fixes $y$. Because the flow
preserves $\mathcal V$, its $x$ component depends only on $x$.
On the leaf $y=0$, $\psi_t$ is a local homothety fixing $p$ by
\eqref{eq:projection-gradient-flow}, and its derivative at $p$ is
$e^{t/2}I$ on $\mathcal H_p$ by $\nabla_X\nabla F=PX/2$.
A homothety preserves affinely parametrized geodesics. Thus, taking
$x$ to be geodesic normal coordinates on this leaf, we have
$\psi_t(x,y)=(e^{t/2}x,y)$ for small $t$. Shrink the product
neighborhood so that its $x$-factor is a ball centered at $0$.
For $t\leq0$, $e^{t/2}x$ stays in this ball and $y$ is fixed, so
the formula holds in the chart for all backward times.

By orthogonality, the metric has the form
\[
 g=g_{ij}(x,y)\,dx^i\,dx^j+g_{ab}(x,y)\,dy^a\,dy^b.
\]
Substituting $\psi_t(x,y)=(e^{t/2}x,y)$ into
\eqref{eq:projection-gradient-flow}, we find
\begin{equation}\label{eq:projection-block-invariance}
 g_{ij}(e^{t/2}x,y)=g_{ij}(x,y),\qquad
 g_{ab}(e^{t/2}x,y)=g_{ab}(x,y)\qquad(t\leq0).
\end{equation}
In the first identity the two $x$ differentials supply the factor
$e^t$ in the pullback, which cancels the $e^t$ on the right of
\eqref{eq:projection-gradient-flow}. As $t\to-\infty$, $e^{t/2}x\to0$,
so \eqref{eq:projection-block-invariance} gives
$g_{ij}(x,y)=g_{ij}(0,y)$ and $g_{ab}(x,y)=g_{ab}(0,y)$.
At $(0,y)$ the flow has
a fixed point, so $dF=0$ there. The Hessian in the $x$ directions
is then given by ordinary second derivatives. By
\eqref{eq:projection-hessian-hypotheses},
\[
 g_{ij}(0,y)=2\frac{\partial^2 F}{\partial x^i\partial x^j}(0).
\]
Since $F$ depends only on $x$, these coefficients are constant.
Thus $g_{ij}$ is a constant Euclidean metric and $g_{ab}$ depends
only on $y$.

For any $q\in M$, \eqref{eq:projection-backward-limit} places
$\psi_t(q)$ in such a product chart for some $t\leq0$. We can pull
the chart back to a neighborhood of $q$ by $\psi_t$.
The identities \eqref{eq:projection-gradient-flow} rescale the
$\mathcal H$ metric by a constant and preserve the $\mathcal V$
metric. Thus the local product structure holds near $q$ as well.
It follows that $P$ is parallel and the $\mathcal H$ leaves are flat.
With both distributions parallel, apply the de Rham decomposition
theorem on the universal cover. Their $J$-invariance makes the product
holomorphic. The lifted $F$ is constant along $N$ and has Hessian
$g_{\mathrm E}/2$ on $\mathbb C^k$. Take the Euclidean origin to be
the projection of a lift of the point $p$ in
\eqref{eq:projection-backward-limit}. The potential and its first
derivative vanish there, so the lifted potential is $|z|^2/4$.
\end{proof}

\begin{proof}[Proof of Theorem \ref{thm:kahler-ricci}]
If $M$ is compact, take $k=0$ and $N=M$. In the noncompact case,
$F\not\equiv0$ by the escaping-trajectory estimate in
Lemma \ref{lem:escaping-trajectory}. By Lemmas \ref{lem:limit-projection}
and \ref{lem:projection-hessian-splitting}, the universal cover has the
holomorphic isometric splitting
\begin{equation}\label{eq:kahler-universal-splitting}
 (\widetilde M,\widetilde g,\widetilde J)
 \cong(\mathbb C^k,g_{\mathrm E},J_{\mathrm E})
       \times(N,g_N,J_N),\qquad \widetilde F(z,y)=|z|^2/4,
\end{equation}
with $k\geq1$. Let $\widetilde f$ be the lift of $f$ to $\widetilde M$.
Since the soliton flow lifts to $\widetilde M$, the lift
$\widetilde F$ is the limit associated with $\widetilde f$
in \eqref{eq:limit-potential-def}.

We first show that $N$ is compact. Suppose that $N$ is noncompact.
Since $N$ is complete, it admits a unit-speed minimizing ray
$\gamma$. By the product splitting \eqref{eq:kahler-universal-splitting}, $t\mapsto(0,\gamma(t))$ is a unit-speed minimizing ray in
$\widetilde M$. Along this ray, $\widetilde F$ vanishes identically
by \eqref{eq:kahler-universal-splitting}. This contradicts
\eqref{eq:limit-potential-ray-asymptotic} for the covering shrinker. 
Hence $N$ is compact.

By \eqref{eq:rescaled-gradient-duality}, $\widetilde f-\widetilde F$
has zero Euclidean gradient and hence depends only on $y$, so
\begin{equation}\label{eq:kahler-product-potential}
 \widetilde f(z,y)=|z|^2/4+f_N(y).
\end{equation}
Here $f_N(y)=\widetilde f(0,y)$.
The soliton equation and \eqref{eq:normalization} restrict to
$N$, so this is a normalized compact K\"ahler-Ricci
shrinker with $\Ric_N\geq0$.

It remains to show that the splitting of $\widetilde M$ descends to $M$. Every deck transformation preserves $\widetilde F$ and its
Hessian, hence the two parallel distributions. It therefore acts
separately on the two factors. Since the deck transformation preserves
$\widetilde F^{-1}(0)=\{0\}\times N$, its Euclidean component fixes the
origin. Thus each deck transformation has the form
\begin{equation}\label{eq:kahler-deck-transformation}
 (z,y)\longmapsto(Uz,\sigma(y)),
\end{equation}
where $U$ is unitary and $\sigma$ is a holomorphic isometry of $N$.
Let $\Gamma$ be the deck group. Its action on $\{0\}\times N$
is free and properly discontinuous, so $N\to N/\Gamma$ is a
covering. If $N$ is a point, $\Gamma$ is trivial. Otherwise the
action preserves $g_N$, $J_N$, and $f_N$, since $f_N$ is the
restriction of the lifted potential to $\{0\}\times N$. Thus
$N/\Gamma$ is a compact K\"ahler-Ricci shrinker. In cohomology its
soliton equation reads $2\pi c_1(N/\Gamma)=[\omega_{N/\Gamma}]/2$.
The anticanonical class is therefore positive, and $N/\Gamma$ is Fano.
Because a smooth complex Fano manifold is simply connected, the connected
covering $N\to N/\Gamma$ is trivial.
Since $\Gamma$ is trivial, the holomorphic isometric product
\eqref{eq:kahler-universal-splitting} is already a product decomposition
of $M$.
\end{proof}

\bibliographystyle{amsplain-doi}
\makeatletter
\renewcommand{\@biblabel}[1]{\@defaultbiblabelstyle{#1}}
\renewcommand{\bibsetup}{}
\makeatother
\bibliography{busemann_tensor_compactness_application}

\end{document}